\documentclass[a4paper,11pt]{amsart}

\usepackage[top=30truemm,bottom=25truemm,left=35truemm,right=35truemm]{geometry}

\usepackage{amsmath}
\usepackage{amssymb}
\usepackage{amsthm}
\usepackage[abbrev,alphabetic]{amsrefs}
\usepackage{amscd}
\usepackage[dvipdfmx]{graphicx}
\usepackage{color}
\usepackage{enumitem}
\usepackage{array}

\usepackage[all,cmtip]{xy}
\usepackage{xypic}

\title[The LSC conjecture implies the PIA conjecture]
{Lower semi-continuity of minimal log discrepancies implies precise inversion of adjunction for dlt pairs}

\author{Yoshinori Gongyo}
\address{Graduate School of Mathematical Sciences, The University of Tokyo, 3-8-1 
Komaba, Meguro-ku, 
Tokyo, 153-8914, Japan.}
\email{gongyo@ms.u-tokyo.ac.jp}

\author{Yusuke Nakamura}
\address{Graduate School of Mathematics, Nagoya University, Furo-cho, Chikusa-ku, Nagoya, 464-8602, Japan.}
\email{y.nakamura@math.nagoya-u.ac.jp}
\urladdr{https://sites.google.com/site/ynakamuraagmath/}

\author{Kohsuke Shibata}
\address{Faculty of Science and Technology, Tokushima University, 2-1 Minamijosanjima, Tokushima, 770-8506, Japan.}
\email{shibata.kohsuke@tokushima-u.ac.jp}


\keywords{minimal log discrepancy, precise inversion of adjunction, lower semi-continuity conjecture}

\newtheorem{thm}{Theorem}[section]
\newtheorem{lem}[thm]{Lemma}

\newtheorem{cor}[thm]{Corollary}
\newtheorem{prop}[thm]{Proposition}

\theoremstyle{definition}
\newtheorem{defi}[thm]{Definition}

\newtheorem{conj}[thm]{Conjecture}

\theoremstyle{remark}
\newtheorem{rmk}[thm]{Remark}

\newtheorem*{ackn}{Acknowledgements}
\newtheorem*{aidisc}{Declaration of generative AI use}
\newtheorem*{noteadded}{Note added}
\newtheorem{setup}[thm]{Setup}

\begin{document}

\maketitle

\begin{abstract}
We show that the lower semi-continuity conjecture for minimal log discrepancies in dimension $n + 1$ implies the precise inversion of adjunction conjecture for dlt pairs in dimension $n$.
\end{abstract}

\section{Introduction}

Throughout this paper, we work over an algebraically closed field $k$ of characteristic zero.

Minimal log discrepancies are fundamental invariants of singularities in birational geometry.
Shokurov showed that the termination of flips follows from two conjectures on minimal log discrepancies, the ACC conjecture and the lower semi-continuity conjecture \cite{Sho04}.
Another basic conjecture is the precise inversion of adjunction conjecture, which compares the minimal log discrepancies of a pair and of its restriction to a divisor.
In this paper, we show that the lower semi-continuity conjecture implies the precise inversion of adjunction conjecture for dlt pairs.

Let $X$ be a normal variety of dimension at least two, let $S$ be a normal prime divisor on $X$, and let $\Delta$ be an effective $\mathbb{R}$-divisor on $X$ having no common components with $S$ such that $K_X + S + \Delta$ is $\mathbb{R}$-Cartier.
Let $\Delta_S := \operatorname{Diff}_S(\Delta)$ be the different (see Section~\ref{subsection:different}), so that
\[
K_S + \Delta_S = (K_X + S + \Delta)|_S.
\]
When $S$ is Cartier, we have $\Delta_S = \Delta|_S$.

\begin{conj}[PIA conjecture, {cf.\ \cite{92}*{17.3}}]\label{conj:PIA}
In the above setting, for every closed point $x \in S$,
\[
\operatorname{mld}_x(X, S + \Delta) = \operatorname{mld}_x(S, \Delta_S)
\]
holds.
\end{conj}

The inequality ``$\le$'' always holds (\cite{92}*{17.2}), and the opposite inequality is the essential part of the conjecture.
For normal Cartier divisors, the conjecture is known to hold when $\dim X \le 4$ (\cite{Sho93}, \cite{NS26b}*{Proposition 6.1}, \cite{NS26d}), when $X$ is smooth \cite{EMY03}, and when $X$ is a local complete intersection \cite{EM04}.
Moreover, it is known to hold when $X$ is a quotient of a complete intersection singularity and $S$ is klt near $x$ \cite{NS22, NS25, NS26a}.
On the other hand, in \cite{NS26b}, a counterexample is constructed for every $\dim X \ge 5$.
In these examples, $S$ is a normal Cartier divisor which is not klt near $x$.
Thus an important remaining case is the case where $\dim X \ge 5$ and $(X, S + \Delta)$ is plt near $x$ (cf.\ \cite{NS26b}*{Question 6.4}).
Note that $(X, S + \Delta)$ is plt near $x$ if and only if $(S, \Delta_S)$ is klt near $x$ by inversion of adjunction \cite{92}*{17.6}.

We recall the lower semi-continuity conjecture due to Ambro \cite{Amb99}.
For a positive integer $d$, we denote by $(\mathrm{LSC})_d$ the following statement:
for every log pair $(Y, B)$ with $\dim Y = d$, the function
\[
Y(k) \to \mathbb{R}_{\ge 0} \cup \{-\infty\}, \qquad y \mapsto \operatorname{mld}_y(Y, B)
\]
on the set $Y(k)$ of closed points is lower semi-continuous with respect to the Zariski topology.
Equivalently, for every $b \in \mathbb{R}$, the set
\[
\{ y \in Y(k) \mid \operatorname{mld}_y(Y, B) \le b \}
\]
is closed in $Y(k)$.
The statement $(\mathrm{LSC})_d$ is known for $d \le 3$ \cite{Amb99}.
It is also known for smooth varieties \cite{EMY03}, for local complete intersection varieties \cite{EM04}, and for varieties with quotient singularities \cite{Nak16}.
Moreover, it is known for varieties with hyperquotient singularities \cite{NS26c}, which was previously proved under the klt assumption \cite{NS22, NS25}.
Recently, Liu announced a proof of $(\mathrm{LSC})_d$ over $\mathbb{C}$ for every $d$ in the preprint \cite{Liu26}*{Theorem 1.1}.

The main result of this paper is the following.

\begin{thm}[$=$ Theorem~\ref{thm:main}]\label{thm:main_intro}
Let $n \ge 2$ be an integer, and assume $(\mathrm{LSC})_{n+1}$.
Then Conjecture~\ref{conj:PIA} holds whenever $\dim X = n$ and $(X, S + \Delta)$ is dlt near $x$.
\end{thm}

As a consequence, we obtain the following, in which the pair $(S, \Delta_S)$ is allowed to be log canonical.

\begin{cor}[$=$ Corollary~\ref{cor:klt}]\label{cor:klt_intro}
Let $n \ge 2$ be an integer, and assume $(\mathrm{LSC})_{n+1}$.
Then Conjecture~\ref{conj:PIA} holds whenever $\dim X = n$, $X$ is $\mathbb{Q}$-Gorenstein near $x$, and $S$ is Cartier and klt near $x$.
\end{cor}

In Theorem~\ref{thm:main_intro} and Corollary~\ref{cor:klt_intro}, it suffices to assume $(\mathrm{LSC})_{n+1}$ over $\mathbb{C}$ (Remark~\ref{rmk:field}).
Hence, if the result announced in \cite{Liu26} holds, then Conjecture~\ref{conj:PIA} holds whenever $(X, S + \Delta)$ is dlt near $x$, and whenever $X$ is $\mathbb{Q}$-Gorenstein near $x$ and $S$ is Cartier and klt near $x$.
Together with \cite{NS26b} and \cite{NS26d}, this would complete the picture of Conjecture~\ref{conj:PIA} for normal Cartier divisors.
The conjecture holds in dimension at most four.
In dimension at least five, it would hold if $(X, S + \Delta)$ is dlt near $x$, while it fails in general.
In the counterexamples in \cite{NS26b}, the divisor $S$ itself is not klt, which is consistent with Corollary~\ref{cor:klt_intro}.
In particular, the dlt assumption in Theorem~\ref{thm:main_intro} could not be replaced by the log canonical assumption.

\medskip
We now explain the idea of proof of Theorem~\ref{thm:main_intro}.
Set $\alpha := \operatorname{mld}_x(X, S + \Delta)$ and $\beta := \operatorname{mld}_x(S, \Delta_S)$, so that $\alpha \le \beta$.

Suppose first that $(X, S + \Delta)$ is plt and $S$ is Cartier, and let $f$ be a local equation of $S$ at $x$.
For a positive integer $N$, we consider the hypersurface
\[
W := (f = t^N u) \subset X \times \mathbb{A}^2_{t, u}
\]
of dimension $n + 1$.
Let $B$ be the closure of $(S + \Delta) \times \mathbb{G}_m$ under the isomorphism $W \cap (t \neq 0) \cong X \times \mathbb{G}_m$.
Consider the line $L$ in $W$ consisting of the points $y_c = (x, c, 0)$ for $c \in k$.
Since $(W, B)$ is a product near $y_c$ for $c \neq 0$, we have $\operatorname{mld}_{y_c}(W, B) = \alpha + 1$.
On the other hand, every prime divisor $F$ over $W$ with center $y_0$ satisfies
\[
\operatorname{ord}_F f = N \operatorname{ord}_F t + \operatorname{ord}_F u \ge N + 1.
\]
Since $(X, S + \Delta)$ is plt, this high order of contact with $S$ forces $a_F(W, B) \ge \beta + 1$ for $N$ sufficiently large.
Hence $(\mathrm{LSC})_{n+1}$ for $(W, B)$ along $L$ gives the inequality $\beta \le \alpha$.

When $S$ is $\mathbb{Q}$-Cartier, we take a regular function $f$ with $\operatorname{div}(f) = rS$, and we replace $W$ by the normalization $W^\nu$ of $(f = t^{rN} u)$.
Then the same argument works (Proposition~\ref{prop:QCartier}).
In general, we reduce the problem to the $\mathbb{Q}$-Cartier case by using a small $\mathbb{Q}$-factorial modification due to \cite{BCHM10}.
Finally, we reduce the dlt case to the plt case by replacing $\Delta$ with $(1 - \varepsilon)\Delta$.

\medskip
This paper is organized as follows.
In Section~\ref{section:prelim}, we recall the definitions of minimal log discrepancies and the different.
In Section~\ref{section:resolution}, we express $\alpha$ and $\beta$ in terms of a log resolution.
In Section~\ref{section:aux}, we construct the auxiliary pair $(W^\nu, B)$ and prove Theorem~\ref{thm:main_intro} when $(X, S + \Delta)$ is plt and $S$ is $\mathbb{Q}$-Cartier.
In Section~\ref{section:proof}, we prove Theorem~\ref{thm:main_intro} and Corollary~\ref{cor:klt_intro}.

\begin{ackn}
The second author would like to thank Mircea Musta{\c{t}}{\u{a}} for discussions in 2015 on the relation between the lower semi-continuity conjecture and the precise inversion of adjunction conjecture.
In those discussions, they tried to relate the two conjectures and to prove them at the same time.
In particular, they looked for a way to relate the precise inversion of adjunction conjecture to the lower semi-continuity conjecture in one higher dimension, which is similar to the method of this paper.
Although the method of this paper was found by generative AI independently of those discussions, it can be regarded as a refined form of this approach. 

The first author is partially supported by JSPS KAKENHI Nos.\ 23K22383, 23K25761 and 25H00587.
The second author is partially supported by Inamori Foundation and by JSPS KAKENHI No.\ 22K13888.
The third author is partially supported by JSPS KAKENHI No.\ 23K12958.
\end{ackn}

\begin{aidisc}
The main idea of this paper was found by generative AI tools, namely ChatGPT and Claude.
This idea consists of the construction of the auxiliary variety $W$ and the reduction of Conjecture~\ref{conj:PIA} to the lower semi-continuity conjecture in one higher dimension by using $W$.
Moreover, almost all of the technical parts of the proofs were developed with the help of these tools.
We also used these tools to check the proofs and to prepare a draft of this paper.
The authors have verified all the arguments in this paper and take full responsibility for its content. 

The authors have been interested in this problem for a long time.
We have mixed feelings about the fact that this problem was solved largely by generative AI.
Nevertheless, we decided to make this result public in this form.
We believe that results obtained with the help of AI should be carefully verified by people who know the problem well and care about it before they are made public.
\end{aidisc}

\begin{noteadded}
After this paper was completed, the second version of \cite{Liu26}, dated December 13, 2026, appeared.
It contains a proof of Conjecture~\ref{conj:PIA} for plt pairs based on the lower semi-continuity in one higher dimension (\cite{Liu26}*{Corollaries 9.1 and 9.2}). 
Apart from this note, we have made no changes to the paper after the second version of \cite{Liu26} appeared.
\end{noteadded}

\section{Preliminaries}\label{section:prelim}

\subsection{Notation}

\begin{itemize}
\item We basically follow the notation and terminology in \cite{KM98} and \cite{Kol13}.

\item Throughout this paper, $k$ is an algebraically closed field of characteristic zero. A \textit{variety} is an integral scheme that is separated and of finite type over $k$.

\item For a variety $X$, we denote by $X(k)$ the set of closed points of $X$ with the Zariski topology.

\item We write $\mathbb{A}^m_{t_1, \dots, t_m}$ for the affine space $\mathbb{A}^m$ with coordinates $t_1, \dots, t_m$.
\end{itemize}

\subsection{Minimal log discrepancies}

A \textit{log pair} $(X, \Delta)$ consists of a normal variety $X$ and an effective $\mathbb{R}$-divisor $\Delta$ on $X$ such that $K_X + \Delta$ is $\mathbb{R}$-Cartier.

\begin{defi}\label{defi:mld}
Let $(X, \Delta)$ be a log pair.
\begin{enumerate}
\item
Let $f \colon Y \to X$ be a proper birational morphism from a normal variety $Y$, and let $E$ be a prime divisor on $Y$.
Let $\Delta_Y$ be the $\mathbb{R}$-divisor on $Y$ defined by $K_Y + \Delta_Y = f^*(K_X + \Delta)$ and $f_*K_Y = K_X$.
The \textit{log discrepancy} of $(X, \Delta)$ at $E$ is defined as
\[
a_E(X, \Delta) := 1 - \operatorname{coeff}_E \Delta_Y.
\]
The image $f(E)$ is called the \textit{center} of $E$ on $X$ and is denoted by $c_X(E)$.

\item
Let $\eta$ be a scheme-theoretic point of $X$ with $\operatorname{codim} \eta \ge 1$, and set
\[
\alpha_\eta := \inf_{c_X(E) = \overline{\{\eta\}}} a_E(X, \Delta),
\]
where the infimum is taken over all prime divisors $E$ over $X$ with $c_X(E) = \overline{\{\eta\}}$.
The \textit{minimal log discrepancy} of $(X, \Delta)$ at $\eta$ is defined by
\[
\operatorname{mld}_\eta(X, \Delta) :=
\begin{cases}
\alpha_\eta & \text{if } \operatorname{codim} \eta \ge 2, \\
\alpha_\eta & \text{if } \operatorname{codim} \eta = 1 \text{ and } \alpha_\eta \ge 0, \\
-\infty & \text{if } \operatorname{codim} \eta = 1 \text{ and } \alpha_\eta < 0.
\end{cases}
\]
For a closed point $x \in X$, we write $\operatorname{mld}_x(X, \Delta)$ for the minimal log discrepancy at $x$.

\item
For a closed subset $W \subset X$, we define
\[
\operatorname{mld}_W(X, \Delta) := \inf_{\eta} \operatorname{mld}_\eta(X, \Delta),
\]
where the infimum is taken over all scheme-theoretic points $\eta \in W$ with $\operatorname{codim} \eta \ge 1$.
\end{enumerate}
\end{defi}

\subsection{Adjunction and the different}\label{subsection:different}

Let $X$ be a normal variety, let $S$ be a normal prime divisor on $X$, and let $\Delta$ be an effective $\mathbb{R}$-divisor on $X$ having no common components with $S$ such that $K_X + S + \Delta$ is $\mathbb{R}$-Cartier.
By \cite{92}*{16.5} (see also \cite{Kol13}*{Section 4.1}), there exists a unique effective $\mathbb{R}$-divisor $\Delta_S := \operatorname{Diff}_S(\Delta)$ on $S$, called the \textit{different}, such that
\[
K_S + \Delta_S = (K_X + S + \Delta)|_S.
\]
If $S$ is Cartier, then $\Delta_S = \Delta|_S$ (see \cite{92}*{16.6, 16.7}).
If $(X, S + \Delta)$ is dlt near a point $x \in S$, then $S$ is normal near $x$ \cite{KM98}*{Corollary 5.52}. 

\begin{rmk}\label{rmk:easy}
In the setting of Conjecture~\ref{conj:PIA}, the inequality
\[
\operatorname{mld}_x(X, S + \Delta) \le \operatorname{mld}_x(S, \Delta_S)
\]
always holds (see \cite{92}*{17.2}).
This also follows from Lemma~\ref{lem:two_minima} below, since the left-hand side is $-\infty$ unless $(X, S + \Delta)$ is log canonical near $x$.
Moreover, if a log pair is not log canonical near a closed point $x$, then its minimal log discrepancy at $x$ is $-\infty$ (see \cite{KM98}*{Corollary 2.31 (1)}).
\end{rmk}

\section{Two minima on a log resolution}\label{section:resolution}

In this section, we express both sides of Conjecture~\ref{conj:PIA} in terms of a fixed log resolution.
We work in the following setting.

\begin{setup}\label{setup:resolution}
Let $X$ be a normal variety of dimension $n \ge 2$, let $S$ be a normal prime divisor on $X$, and let $\Delta$ be an effective $\mathbb{R}$-divisor on $X$ having no common components with $S$ such that $K_X + S + \Delta$ is $\mathbb{R}$-Cartier.
Suppose that $(X, S + \Delta)$ is log canonical.
Let $x \in S$ be a closed point, and set
\[
\alpha := \operatorname{mld}_x(X, S + \Delta), \qquad
\beta := \operatorname{mld}_x(S, \Delta_S).
\]
Let $\pi \colon Y \to X$ be a log resolution of $(X, S + \Delta)$ such that $\mathfrak{m}_x \mathcal{O}_Y$ is invertible, where $\mathfrak{m}_x$ is the maximal ideal of $x$.
Let $S_Y$ be the strict transform of $S$.
Let $E_1, \dots, E_l$ be the prime divisors on $Y$ which are contained in the exceptional locus of $\pi$ or in the strict transform of $\operatorname{Supp} \Delta$.
We write
\[
K_Y + S_Y + \sum_{i = 1}^{l} (1 - a_i) E_i = \pi^*(K_X + S + \Delta).
\]
Then $a_i \ge 0$ for every $i$, since $(X, S + \Delta)$ is log canonical.
We set
\[
I := \{ i \mid \pi(E_i) = \{x\} \}, \qquad
J := \{ i \in I \mid E_i \cap S_Y \neq \emptyset \} \subset I.
\]
\end{setup}

\begin{lem}\label{lem:two_minima}
In Setup~\ref{setup:resolution}, we have
\[
\alpha = \min_{i \in I} a_i, \qquad \beta = \min_{i \in J} a_i.
\]
In particular, $\alpha \le \beta$.
\end{lem}

\begin{proof}
Since $\mathfrak{m}_x \mathcal{O}_Y$ is invertible, $\pi^{-1}(x)$ is a divisor on $Y$.
Hence $\pi^{-1}(x) = \bigcup_{i \in I} E_i$ set-theoretically.
For every $i \in I$, we have $c_X(E_i) = \{x\}$, and hence $\alpha \le \min_{i \in I} a_i$.
We show the opposite inequality.
Let $F$ be a prime divisor over $X$ with $c_X(F) = \{x\}$.
Since $(Y, S_Y + \sum_i E_i)$ is log canonical, we have
\[
a_F(X, S + \Delta) = a_F\Bigl(Y, S_Y + \sum_i E_i\Bigr) + \sum_i a_i \operatorname{ord}_F E_i
\ge \sum_i a_i \operatorname{ord}_F E_i.
\]
Since $c_Y(F) \subset \pi^{-1}(x)$, we have $c_Y(F) \subset E_{i_0}$ for some $i_0 \in I$.
Since $a_i \ge 0$ for every $i$, we obtain $a_F(X, S + \Delta) \ge a_{i_0} \ge \min_{i \in I} a_i$.
This proves the first equality $\alpha = \min_{i \in I} a_i$.

We prove the second equality.
By adjunction, we have
\[
K_{S_Y} + \sum_i (1 - a_i) E_i|_{S_Y} = (\pi|_{S_Y})^*(K_S + \Delta_S).
\]
Moreover, $\sum_i E_i|_{S_Y}$ is a simple normal crossing divisor on $S_Y$.
Since $\mathfrak{m}_x \mathcal{O}_{S_Y}$ is invertible, $(\pi|_{S_Y})^{-1}(x)$ is the union of $E_i \cap S_Y$ for $i \in J$. 
Every irreducible component of $E_i \cap S_Y$ with $i \in J$ is a prime divisor over $S$ with center $x$, and its log discrepancy with respect to $(S, \Delta_S)$ is $a_i$.
Hence the same argument as above on $S_Y$ proves the second equality $\beta = \min_{i \in J} a_i$.
\end{proof}

\section{The auxiliary pair}\label{section:aux}

In this section, we prove Theorem~\ref{thm:main_intro} when $(X, S + \Delta)$ is plt near $x$ and $S$ is $\mathbb{Q}$-Cartier near $x$.
We work in the following setting.

\begin{setup}\label{setup:aux}
We work in Setup~\ref{setup:resolution}.
Suppose moreover that $X$ is affine, $(X, S + \Delta)$ is plt, and $\lfloor \Delta \rfloor = 0$.
Then $a_i > 0$ for every $i$.
Suppose also that there exist a positive integer $r$ and a regular function $f$ on $X$ such that $\operatorname{div}_X(f) = rS$.
We write
\[
\operatorname{div}_Y(f) = r S_Y + \sum_{i = 1}^{l} m_i E_i, \qquad
C := \max_{1 \le i \le l} \frac{m_i}{a_i} \in \mathbb{R}_{>0}.
\]
Note that $m_i \ge 0$ for every $i$.
If $m_i > 0$, then $E_i$ is $\pi$-exceptional. 
For $i \in I$, we have $m_i > 0$ since $f$ vanishes at $x$. 

Let $N$ be a positive integer.
We set
\[
W := (f = t^{rN} u) \subset X \times \mathbb{A}^2_{t, u},
\]
and let $\nu \colon W^\nu \to W$ be the normalization.
We set $\overline{X} := X \times \mathbb{A}^1_t$ and $\overline{Y} := Y \times \mathbb{A}^1_t$.
Let $\varphi \colon W^\nu \to \overline{X}$ be the composite of $\nu$ and the projection $W \to \overline{X}$ forgetting $u$, and let $\overline{\pi} := \pi \times \mathrm{id} \colon \overline{Y} \to \overline{X}$.
These varieties and morphisms fit into the following commutative diagram:
\[
\xymatrix{
& W^\nu \ar[r]^-{\nu} \ar[d]_-{\varphi} & W \ar[ld] \ar@{}[r]|-{\textstyle \subset} & X \times \mathbb{A}^2_{t, u} \\
\overline{Y} = Y \times \mathbb{A}^1_t \ar[r]^-{\overline{\pi}} \ar[d] & \overline{X} = X \times \mathbb{A}^1_t \ar[d] & & \\
Y \ar[r]^-{\pi} & X & &
}
\]
The morphism $\varphi$ is birational by Lemma~\ref{lem:aux}~(1) below, but it is not proper, since its image does not contain $(X \setminus S) \times \{0\}$.
For a divisor $G$ on $X$ or on $Y$, we write $\overline{G} := G \times \mathbb{A}^1_t$, which is a divisor on $\overline{X}$ or on $\overline{Y}$.
We choose the canonical divisors $K_{W^\nu}$, $K_{\overline{X}}$ and $K_{\overline{Y}}$ to be the divisors of a common nonzero rational differential form of top degree.
\end{setup}

\begin{lem}\label{lem:aux}
In Setup~\ref{setup:aux}, the following hold.
\begin{enumerate}
\item $W$ is a variety, and $\varphi$ induces an isomorphism
\[
W^\nu \cap (t \neq 0) \xrightarrow{\ \sim\ } X \times \mathbb{G}_m.
\]
In particular, $\varphi$ is birational.

\item There is exactly one prime divisor $D$ on $W^\nu$ contained in $(t = 0)$.
It dominates $S$, and $\operatorname{ord}_D t = 1$.

\item Let $B$ be the closure of $(S + \Delta) \times \mathbb{G}_m$ under the isomorphism in (1). Then
\[
K_{W^\nu} + B = \varphi^*(K_{\overline{X}} + \overline{S} + \overline{\Delta}).
\]
In particular, $(W^\nu, B)$ is a log pair of dimension $n + 1$.

\item Let $L$ be the closure of $\{x\} \times \mathbb{G}_m$ in $W^\nu$ under the isomorphism in (1). Then $\nu$ induces an isomorphism from $L$ onto the line
\[
L_0 := \{ (x, c, 0) \mid c \in k \} \subset W.
\]
\end{enumerate}
\end{lem}

\begin{proof}
(1)
Write $X = \operatorname{Spec} R$ and $A_0 := R[t, u]/(t^{rN} u - f)$.
The element $t$ is prime in $R[t, u]$, and it does not divide $t^{rN} u - f$ since $f \neq 0$.
Hence the multiplication by $t$ on $A_0$ is injective.
Since $(A_0)_t \cong R[t, t^{-1}]$ is a domain, so is $A_0$.
Thus $W$ is a variety.
Moreover, $W \cap (t \neq 0) \cong X \times \mathbb{G}_m$ is normal, and hence $\nu$ is an isomorphism over $(t \neq 0)$.

(2)
Set-theoretically, the closed subset $W \cap (t = 0)$ is $S \times \mathbb{A}^1_u$, which is irreducible of dimension $n$.
Since $\nu$ is finite, every prime divisor on $W^\nu$ contained in $(t = 0)$ dominates $S \times \mathbb{A}^1_u$.
Hence we may work over an open subset $X^\circ \subset X$ which meets $S$.
We take $X^\circ$ so that $X^\circ$ and $S \cap X^\circ$ are smooth, $\operatorname{Supp} \Delta \cap X^\circ = \emptyset$, and there exists a regular function $s$ on $X^\circ$ with the following properties:
$S \cap X^\circ = (s = 0)$, $ds$ does not vanish on $X^\circ$, and $f = h s^r$ for a unit $h$ on $X^\circ$.
Set
\[
W' := (s = t^N w) \subset X^\circ \times \mathbb{A}^2_{t, w}.
\]
Since $ds$ does not vanish, $W'$ is smooth.
The morphism $W' \to W \times_X X^\circ$ given by $u = h w^r$ is finite since $w^r = h^{-1} u$.
It is an isomorphism over $(t \neq 0)$ since $w = s t^{-N}$ there.
Hence $W'$ is the inverse image of $X^\circ$ in $W^\nu$.
On $W'$, the closed subset $(t = 0)$ is $(S \cap X^\circ) \times \mathbb{A}^1_w$, which is irreducible.
Moreover, $t$ is a part of a system of local coordinates of $W'$.
This shows (2).

(3)
By (1), the equality holds on $W^\nu \setminus D$.
Hence it suffices to compare the coefficients of $D$, and we may work on $W'$.
Let $s, x_2, \dots, x_n$ be local coordinates of $X^\circ$ at a general point of $S$.
Changing the rational form by a nonzero rational function does not affect the equality.
Thus we may assume that the rational form is $ds \wedge dx_2 \wedge \dots \wedge dx_n \wedge dt$.
Then $K_{\overline{X}} = 0$ near the generic point of $\varphi(D) = S \times \{0\}$.
On $W'$, we have
\[
ds \wedge dt = t^N dw \wedge dt,
\]
and hence the coefficient of $D$ in $K_{W^\nu}$ is $N$.
On the other hand, $\varphi^* \overline{S} = \operatorname{div}(s) = (w = 0) + N D$ near $D$, and $(w = 0)$ is the closure of $S \times \mathbb{G}_m$.
Since $B = (w = 0)$ near $D$ and $\overline{\Delta} = 0$ on $X^\circ \times \mathbb{A}^1_t$, the coefficients of $D$ on both sides are $N$.
This shows (3).

(4)
Since $f(x) = 0$, the line $L_0$ is contained in $W$, and $L_0 \cap (t \neq 0)$ corresponds to $\{x\} \times \mathbb{G}_m$.
The induced morphism $L \to L_0$ is finite and birational.
Since $L_0 \cong \mathbb{A}^1$ is normal, it is an isomorphism.
\end{proof}

In Setup~\ref{setup:aux}, we use the notation $B$ and $L$ in Lemma~\ref{lem:aux}.
For $c \in k$, we denote by $y_c \in L$ the point over $(x, c, 0) \in L_0$.

\begin{prop}\label{prop:line}
In Setup~\ref{setup:aux}, the following hold.
\begin{enumerate}
\item $\operatorname{mld}_{y_c}(W^\nu, B) = \alpha + 1$ for every $c \in k \setminus \{0\}$.
\item If $rN > C\beta$, then $\operatorname{mld}_{y_0}(W^\nu, B) \ge \beta + 1$.
\end{enumerate}
\end{prop}

\begin{proof}
(1)
Let $c \in k \setminus \{0\}$.
By Lemma~\ref{lem:aux}~(1) and (4), the pair $(W^\nu, B)$ is isomorphic to $(X \times \mathbb{G}_m, (S + \Delta) \times \mathbb{G}_m)$ near $y_c$, and $y_c$ corresponds to $(x, c)$.
Hence 
\[
\operatorname{mld}_{y_c}(W^\nu, B) =
\operatorname{mld}_{(x,c)} \bigl( X \times \mathbb{G}_m, (S + \Delta) \times \mathbb{G}_m \bigr) = 
\operatorname{mld}_x(X, S + \Delta) + 1 = \alpha + 1
\]
by \cite{Amb99}*{Remark 2.7}, since $\operatorname{mld}_c(\mathbb{G}_m, 0) = 1$.

(2)
Let $F$ be a prime divisor over $W^\nu$ with $c_{W^\nu}(F) = \{y_0\}$.
Since $\varphi(y_0) = (x, 0)$, the divisor $F$ has a center on $\overline{X}$.
Since $\overline{\pi}$ is proper, $F$ also has a center on $\overline{Y}$, and $c_{\overline{Y}}(F) \subset \pi^{-1}(x) \times \{0\}$.
By Lemma~\ref{lem:aux}~(3), we have
\[
a_F(W^\nu, B) = a_F\Bigl(\overline{Y}, \overline{S_Y} + \sum_i (1 - a_i) \overline{E_i}\Bigr).
\]
This holds although $\varphi$ is not proper, since log discrepancies are computed near the generic point of $F$.
Since $\bigl( \overline{Y}, \overline{S_Y} + \sum_i \overline{E_i} + (t = 0) \bigr)$ is log canonical, we obtain
\[
a_F(W^\nu, B) \ge \operatorname{ord}_F t + \sum_i a_i \operatorname{ord}_F \overline{E_i}.
\]
We have $\operatorname{ord}_F t \ge 1$ since $t$ vanishes at $y_0$.
Hence it suffices to show $\sum_i a_i \operatorname{ord}_F \overline{E_i} \ge \beta$.

\[
\xymatrix@C=1em{
F \ar@{.>}[d] \ar@{.>}@/^1.5pc/[rrrrr] & & & W^\nu \ar[d]_-{\varphi} & \ni & y_0 \ar@{|->}[d] \\
c_{\overline{Y}}(F) \ar[d] & \subset & \overline{Y} \ar[r]^-{\overline{\pi}} \ar[d] & \overline{X} \ar[d] & \ni & (x, 0) \ar@{|->}[d] \\
\pi^{-1}(x) & \subset & Y \ar[r]^-{\pi} \ar@{}[d]|-{\textstyle\cup} & X \ar@{}[d]|-{\textstyle\cup} & \ni & x \\
& & S_Y,\ E_i & S & &
}
\]

Suppose first that $c_{\overline{Y}}(F) \subset \overline{S_Y}$.
Since $c_{\overline{Y}}(F) \subset \pi^{-1}(x) \times \{0\}$, there exists $j \in I$ with $c_{\overline{Y}}(F) \subset \overline{E_j} \cap \overline{S_Y}$.
Then $j \in J$, and hence
\[
\sum_i a_i \operatorname{ord}_F \overline{E_i} \ge a_j \ge \beta
\]
by Lemma~\ref{lem:two_minima}.

Suppose next that $c_{\overline{Y}}(F) \not\subset \overline{S_Y}$, that is, $\operatorname{ord}_F \overline{S_Y} = 0$.
Since $t$ and $u$ vanish at $y_0$, we have
\[
\operatorname{ord}_F f = rN \operatorname{ord}_F t + \operatorname{ord}_F u \ge rN + 1 > C\beta.
\]
On the other hand, we have
\[
\operatorname{ord}_F f = \sum_i m_i \operatorname{ord}_F \overline{E_i} \le C \sum_i a_i \operatorname{ord}_F \overline{E_i}.
\]
Since $C > 0$, we obtain $\sum_i a_i \operatorname{ord}_F \overline{E_i} > \beta$.
This completes the proof.
\end{proof}

\begin{prop}\label{prop:QCartier}
Let $n \ge 2$ be an integer, and assume $(\mathrm{LSC})_{n+1}$.
Then Conjecture~\ref{conj:PIA} holds whenever $\dim X = n$, $S$ is $\mathbb{Q}$-Cartier near $x$, and $(X, S + \Delta)$ is plt near $x$.
\end{prop}

\begin{proof}
Shrinking $X$ around $x$, we may assume that $X$ is affine, $(X, S + \Delta)$ is plt and $\lfloor \Delta \rfloor = 0$.
We may also assume that $\operatorname{div}_X(f) = rS$ for a positive integer $r$ and a regular function $f$ on $X$.
We take $\pi \colon Y \to X$ as in Setup~\ref{setup:resolution}, and we take a positive integer $N$ with $rN > C\beta$.
Then we are in Setup~\ref{setup:aux}.

By Lemma~\ref{lem:aux}~(3), $(W^\nu, B)$ is a log pair of dimension $n + 1$.
By $(\mathrm{LSC})_{n+1}$, the set
\[
Z := \{ y \in W^\nu(k) \mid \operatorname{mld}_y(W^\nu, B) \le \alpha + 1 \}
\]
is closed in $W^\nu(k)$.
By Proposition~\ref{prop:line}~(1), $Z$ contains $y_c$ for every $c \neq 0$.
Since $L \cong \mathbb{A}^1$ by Lemma~\ref{lem:aux}~(4), these points are dense in $L$, and hence $y_0 \in Z$.
Together with Proposition~\ref{prop:line}~(2), we obtain
\[
\beta + 1 \le \operatorname{mld}_{y_0}(W^\nu, B) \le \alpha + 1.
\]
Thus $\beta \le \alpha$.
The opposite inequality follows from Lemma~\ref{lem:two_minima}.
\end{proof}

\section{Proofs of the main results}\label{section:proof}

In this section, we prove Theorem~\ref{thm:main_intro} and Corollary~\ref{cor:klt_intro}.
We first prove the following continuity lemma.
We use it to reduce the dlt case to the plt case, and in the proof of Corollary~\ref{cor:klt_intro}.

\begin{lem}\label{lem:continuity}
Let $(Z, B)$ be a log pair, and let $x \in Z$ be a closed point.
Let $D$ be an effective $\mathbb{R}$-Cartier divisor on $Z$ such that $D \le B$.
Then
\[
\lim_{\varepsilon \to +0} \operatorname{mld}_x(Z, B - \varepsilon D) = \operatorname{mld}_x(Z, B).
\]
\end{lem}

\begin{proof}
Suppose first that $(Z, B)$ is log canonical near $x$.
Then, there exists a prime divisor $E$ over $Z$ such that $c_Z(E) = \{x\}$ and $a_E(Z, B) = \operatorname{mld}_x(Z, B)$ (cf.\ Lemma~\ref{lem:two_minima}).
Since $D$ is effective and $\mathbb{R}$-Cartier, we have
\[
\operatorname{mld}_x(Z, B) \le \operatorname{mld}_x(Z, B - \varepsilon D) \le a_E(Z, B - \varepsilon D) = \operatorname{mld}_x(Z, B) + \varepsilon \operatorname{ord}_E D,
\]
where $\operatorname{ord}_E D$ denotes the coefficient of $E$ in the pullback of $D$.
Letting $\varepsilon \to +0$, we obtain the assertion.

Suppose next that $(Z, B)$ is not log canonical near $x$.
Then there exists a prime divisor $E$ over $Z$ such that $x \in c_Z(E)$ and $a_E(Z, B) < 0$.
Since $a_E(Z, B - \varepsilon D) = a_E(Z, B) + \varepsilon \operatorname{ord}_E D$, we have $a_E(Z, B - \varepsilon D) < 0$ for every sufficiently small $\varepsilon > 0$.
Hence $(Z, B - \varepsilon D)$ is not log canonical near $x$, and both sides are $-\infty$ by Remark~\ref{rmk:easy}.
\end{proof}

We now prove Theorem~\ref{thm:main_intro}.

\begin{thm}\label{thm:main}
Let $n \ge 2$ be an integer, and assume $(\mathrm{LSC})_{n+1}$.
Then Conjecture~\ref{conj:PIA} holds whenever $\dim X = n$ and $(X, S + \Delta)$ is dlt near $x$.
\end{thm}

\begin{proof}
Let $X$, $S$, $\Delta$ and $x$ be as in Conjecture~\ref{conj:PIA} with $\dim X = n$, and suppose that $(X, S + \Delta)$ is dlt near $x$.
Shrinking $X$ around $x$, we may assume that $X$ is quasi-projective and $(X, S + \Delta)$ is dlt.
By \cite{BCHM10}*{Lemma 10.2}, there exists a small projective birational morphism $g \colon X' \to X$ from a $\mathbb{Q}$-factorial normal variety $X'$ such that $-S'$ is $g$-nef, where $S'$ denotes the strict transform of $S$.
Set $W := g^{-1}(x)$.
Since $-S'$ is $g$-nef and $S' \cap W \neq \emptyset$, we have $W \subset S'$ (see \cite{KM98}*{Lemma 3.39 (2)}).

Let $\Delta'$ be the strict transform of $\Delta$.
Since $g$ is small, we have
\[
K_{X'} + S' + \Delta' = g^*(K_X + S + \Delta).
\]
Since $g$ is small and the smooth locus of $X$ is $\mathbb{Q}$-factorial, $g$ is an isomorphism over the smooth locus of $X$ (see \cite{BCHM10}*{Lemma 3.6.2 (3)}).
In particular, $g$ is an isomorphism over the locus where $(X, S + \Delta)$ is log smooth.
Hence $(X', S' + \Delta')$ is dlt.
In particular, $S'$ is normal.
Restricting the above equation to $S'$, we obtain
\[
K_{S'} + \Delta'_{S'} = (g|_{S'})^*(K_S + \Delta_S),
\]
where $\Delta'_{S'} := \operatorname{Diff}_{S'}(\Delta')$.
Since $W \subset S'$ and $W = (g|_{S'})^{-1}(x)$, we have
\[
\operatorname{mld}_x(X, S + \Delta) = \operatorname{mld}_W(X', S' + \Delta'), \quad
\operatorname{mld}_x(S, \Delta_S) = \operatorname{mld}_W(S', \Delta'_{S'}).
\]
Hence it suffices to show
\[
\operatorname{mld}_{\eta_Z}(X', S' + \Delta') = \operatorname{mld}_{\eta_Z}(S', \Delta'_{S'})
\]
for every irreducible closed subset $Z \subset W$, where $\eta_Z$ denotes the generic point of $Z$.
By \cite{Amb99}*{Proposition 2.1}, there exists a closed point $y \in Z$ such that
\begin{align*}
\operatorname{mld}_y(X', S' + \Delta') &= \operatorname{mld}_{\eta_Z}(X', S' + \Delta') + \dim Z, \\
\operatorname{mld}_y(S', \Delta'_{S'}) &= \operatorname{mld}_{\eta_Z}(S', \Delta'_{S'}) + \dim Z. 
\end{align*}
Thus it suffices to show
\[\tag{$\diamondsuit$}
\operatorname{mld}_y(X', S' + \Delta') = \operatorname{mld}_y(S', \Delta'_{S'})
\]
for every closed point $y \in W$.

Since $X'$ is $\mathbb{Q}$-factorial, the divisors $S'$ and $\Delta'$ are $\mathbb{R}$-Cartier.
Let $0 < \varepsilon < 1$.
Then $\bigl( X', S' + (1 - \varepsilon) \Delta' \bigr)$ is plt.
Moreover, we have
\[
\operatorname{Diff}_{S'}\bigl((1 - \varepsilon) \Delta'\bigr) = \Delta'_{S'} - \varepsilon \Delta'|_{S'}. 
\]
Hence, by Proposition~\ref{prop:QCartier}, we have
\[
\operatorname{mld}_y\bigl(X', S' + (1 - \varepsilon) \Delta'\bigr) = \operatorname{mld}_y\bigl(S', \Delta'_{S'} - \varepsilon \Delta'|_{S'}\bigr)
\]
for every $0 < \varepsilon < 1$. Note here that $\Delta'|_{S'} \le \Delta'_{S'}$. 
Therefore, letting $\varepsilon \to +0$, we obtain ($\diamondsuit$) by Lemma~\ref{lem:continuity}.
This completes the proof.
\end{proof}

Finally, we prove Corollary~\ref{cor:klt_intro}, which treats the case where $S$ is Cartier.
The idea is to approximate $\Delta$ by $t\Delta$ with $t < 1$.

\begin{cor}\label{cor:klt}
Let $n \ge 2$ be an integer, and assume $(\mathrm{LSC})_{n+1}$.
Let $X$ be a normal variety of dimension $n$, let $S$ be a normal prime divisor on $X$, and let $\Delta$ be an effective $\mathbb{R}$-divisor on $X$ having no common components with $S$ such that $K_X + S + \Delta$ is $\mathbb{R}$-Cartier.
Let $x \in S$ be a closed point.
Suppose that $X$ is $\mathbb{Q}$-Gorenstein near $x$ and that $S$ is Cartier and klt near $x$.
Then
\[
\operatorname{mld}_x(X, S + \Delta) = \operatorname{mld}_x(S, \Delta|_S).
\]
\end{cor}

\begin{proof}
Since $S$ is Cartier, we have $\Delta_S = \Delta|_S$.
Suppose first that $(X, S + \Delta)$ is not log canonical near $x$.
Then $(S, \Delta|_S)$ is not log canonical near $x$ by inversion of adjunction for log canonicity \cite{Kaw07}.
Hence both sides are $-\infty$ by Remark~\ref{rmk:easy}.

Suppose next that $(X, S + \Delta)$ is log canonical near $x$.
Shrinking $X$ around $x$, we may assume that $X$ is $\mathbb{Q}$-Gorenstein, $S$ is Cartier and klt, and $(X, S + \Delta)$ is log canonical.
Then $K_X + S$ is $\mathbb{Q}$-Cartier, and hence $\Delta$ is $\mathbb{R}$-Cartier.
Since $S$ is klt, the pair $(X, S)$ is plt by inversion of adjunction \cite{92}*{17.6}. 
Since $(X, S + \Delta)$ is log canonical, 
$(X, S + t\Delta)$ is plt for any $0 \le t < 1$. 
By Theorem~\ref{thm:main}, we obtain
\[
\operatorname{mld}_x(X, S + t\Delta) = \operatorname{mld}_x(S, t\Delta|_S).
\]
Hence, letting $t \to 1 - 0$, we obtain the assertion by Lemma~\ref{lem:continuity}.
\end{proof}

\begin{rmk}\label{rmk:field}
In Theorem~\ref{thm:main}, it suffices to assume $(\mathrm{LSC})_{n+1}$ over $\mathbb{C}$.
This follows from the Lefschetz principle as follows.
The data $X$, $S$, $\Delta$ and $x$ are defined over an algebraically closed subfield $k_0 \subset k$ of finite transcendence degree over $\mathbb{Q}$, and $k_0$ embeds into $\mathbb{C}$.
Both sides of the equality in Conjecture~\ref{conj:PIA} and the dlt condition are computed on suitable log resolutions (Lemma~\ref{lem:two_minima} and \cite{KM98}*{Theorem 2.44}).
Hence they do not change under base change between algebraically closed fields.
Therefore, the assertion over $k$ follows from that over $\mathbb{C}$.
The same holds for Corollary~\ref{cor:klt}, since its proof uses $(\mathrm{LSC})_{n+1}$ only through Theorem~\ref{thm:main}.
\end{rmk}

\end{document}